\documentclass[11pt,reqno]{amsart}
\usepackage[T1]{fontenc}
\usepackage{lmodern}
\usepackage{amsmath,amssymb,mathtools}
\usepackage[letterpaper,textwidth=6.12in,textheight=9.00in,centering]{geometry}
\usepackage[hidelinks]{hyperref}
\hypersetup{pdftitle={Negative powers of nef line bundles and threefold abundance},
  pdfauthor={Xinyu Du},pdfsubject={Algebraic geometry}}
\newtheorem{theorem}{Theorem}[section]
\newtheorem{lemma}[theorem]{Lemma}
\newtheorem{proposition}[theorem]{Proposition}
\newtheorem{corollary}[theorem]{Corollary}
\theoremstyle{remark}

\newcommand{\OO}{\mathcal O}
\newcommand{\QQ}{\mathbb Q}
\newcommand{\RR}{\mathbb R}
\newcommand{\Pic}{\operatorname{Pic}}
\newcommand{\Alb}{\operatorname{Alb}}
\newcommand{\Hom}{\operatorname{Hom}}
\newcommand{\Ext}{\operatorname{Ext}}
\newcommand{\et}{\mathrm{\acute et}}
\numberwithin{equation}{section}
\allowdisplaybreaks[1]
\title[Negative powers of nef line bundles]{Negative powers of nef line bundles\\ and threefold abundance}
\author{Xinyu Du}
\date{}

\begin{document}
\begin{abstract}
Let \(L\) be a nef line bundle of numerical dimension one on a smooth
projective variety \(Y\) over an algebraically closed field of positive
characteristic. If its nef dimension is
greater than one, we prove that \(h^1(Y,P\otimes L^{-m})=O(\log(m+1))\),
uniformly over numerically trivial line bundles \(P\). The bound is
constant if the positive numerical ray of \(L\) contains no effective
divisor class. For an effective ray we describe the contributing
sections by the orders of a line bundle on successive thickenings.
On Totaro's rational surfaces this gives
\(\limsup_{m\to\infty} h^1(Y,L^{-m})/\log_p m=1/2\), whereas
\(h^1(Y,L^{-p^a})=0\) for every \(a\ge0\).
For a nef log canonical divisor \(D=K_X+\Delta\) of
numerical dimension one on a projective threefold, the estimate implies
semiampleness when \(\rho^*D\cdot(K_Y^2+c_2(T_Y))>0\) on a smooth
resolution \(\rho:Y\to X\). This criterion includes characteristic three
and arbitrary Cartier index. For a terminal threefold with nef
\(K_X\), \(\nu(K_X)=1\) and \(n(K_X)=3\), we obtain
\(\rho^*K_X\cdot c_2(T_Y)=0\) on a resolution that is an
isomorphism over the smooth locus. If \(\Alb(Y)=0\) and all
plurigenera vanish, the \'etale fundamental group of \(Y\) has
order at most three.
\end{abstract}
\maketitle

\section{Introduction}

Let \(D=K_X+\Delta\) be a nef log canonical divisor on a projective
threefold over an algebraically closed field of positive characteristic.
When \(\nu(D)=1\), the Riemann--Roch polynomial on a smooth model
has degree at most one. To obtain sections from a positive linear coefficient
one must control a first cohomology group of negative powers of \(D\).
We give such a bound for arbitrary nef line bundles of numerical
dimension one.

\begin{theorem}\label{thm:negative}
Let \(Y\) be a smooth projective variety of dimension at least two over
an algebraically closed field of characteristic \(p>0\). Let \(L\) be
a nef Cartier divisor with \(\nu(L)=1\) and \(n(L)>1\). There is a
constant \(C=C(Y,L)\) such that for every numerically trivial line
bundle \(P\) on \(Y\) and every \(m\ge1\),
\[
 h^1\bigl(Y,P(-mL)\bigr)\le C+\log_2(m+1).
\]
If the numerical ray \(\RR_{>0}[L]\) contains no class of a nonzero
effective Cartier divisor, the left hand side is bounded independently of
both \(m\) and \(P\).
\end{theorem}

The two cases use different features of the numerical ray. In the
absence of an effective class, a nonzero cohomology class defines a
stable rank-two bundle in a bounded family. If the ray does contain an
effective class, we work on the thickenings of a connected divisor.
The thicknesses which contribute a section must grow by a factor
greater than two. This accounts for the logarithm. The assumption on
nef dimension is essential. For \(Y=C\times S\), with \(C\) a smooth
projective curve and \(S\) a connected smooth projective variety of
positive dimension, the pullback \(L\) of
a positive-degree divisor \(A\) on \(C\) has
\(h^1(Y,-mL)=m\deg A+g(C)-1\) for \(m\ge1\), by the K\"unneth
formula and Riemann--Roch on \(C\).

There is a distinction even among effective rays. Suppose that \(T\)
is a connected effective representative of such a ray, with the
common divisor of its multiplicities removed. If its normal bundle
on \(T\) has infinite order, the bound is again constant. With
finite order on \(T\), the orders on its higher thickenings
determine the size of \(H^0(mT,\OO_{mT})\) exactly. The following
application describes the oscillation this can produce. The surfaces
and curves are those constructed by Totaro \cite[Thm.~6.1]{Tot}.

\begin{theorem}\label{thm:example}
In each characteristic \(p>0\) there is a smooth projective rational
surface \(S\) and a smooth curve \(C\subset S\) with \(C^2=0\),
\(\nu(C)=1\) and \(n(C)=2\), for which
\[
 \limsup_{m\to\infty}\frac{h^1(S,\OO_S(-mC))}{\log_p m}
       =\frac12,\qquad h^1(S,\OO_S(-p^aC))=0\quad(a\ge0).
\]
The same cohomology dimensions occur for a nef Cartier divisor of
numerical dimension one and nef dimension two on a smooth projective
threefold.
\end{theorem}

The logarithmic term in Theorem~\ref{thm:negative} thus cannot be
replaced by a bounded function, even for a single line bundle and a
fixed twist. In the applications to adjoint divisors it is the
sublinear growth that matters. The dimension-one Riemann--Roch
polynomial has only one nonconstant coefficient, and the following
criterion reads semiampleness from its sign.

\begin{theorem}\label{thm:adjoint}
Let \((X,\Delta)\) be a projective log canonical threefold over an
algebraically closed field of characteristic \(p>0\), with effective
rational boundary. Suppose that \(D=K_X+\Delta\) is nef and
\(\QQ\)-Cartier, and that \(\nu(D)=1\). Then \(D\) is semiample if
some smooth projective resolution \(\rho:Y\to X\) satisfies
\begin{equation}\label{eq:theta}
          \rho^*D\cdot\bigl(K_Y^2+c_2(T_Y)\bigr)>0.
\end{equation}
\end{theorem}

For terminal threefolds, a resolution which is an isomorphism over the
smooth locus gives a slightly more precise statement. We use
\(\OO_X(jK_X)\) for the divisorial sheaf, including when \(jK_X\)
is not Cartier.

\begin{theorem}\label{thm:terminal}
Let \(X\) be a projective terminal threefold over an algebraically
closed field of characteristic \(p>0\). Suppose that \(K_X\) is nef,
\(\nu(K_X)=1\) and \(n(K_X)=3\). Let \(\rho:Y\to X\) be a smooth
projective resolution which is an isomorphism over \(X_{\rm reg}\).
Then
\begin{equation}\label{eq:boundary}
                     \rho^*K_X\cdot c_2(T_Y)=0 .
\end{equation}
If \(\Alb(Y)=0\) and \(\kappa(X,K_X)=-\infty\), then
\(\#\pi_1^{\et}(Y)\le3\). More explicitly, when \(\Alb(Y)=0\),
a connected finite \'etale cover of \(Y\) of degree four implies
\(H^0(X,\OO_X(8K_X))\ne0\), and a cover of degree at least five
implies \(H^0(X,\OO_X(K_X))\ne0\).
\end{theorem}

Miyaoka proved abundance in numerical dimension one for minimal
complex threefolds \cite{Miy}. In positive characteristic, Witaszek
proved semiampleness in nef dimension one for log canonical threefolds
\cite[Prop.~4.5 in the preprint]{Wit}. Xu and Zhang used foliations,
Riemann--Roch and Hodge--Witt theory to establish nonvanishing for
terminal threefolds when \(p>5\) \cite{XZ}. Their arguments in
Sections 2 and 4 underlie Theorem~\ref{thm:terminal}. Bernasconi,
Witaszek and Xu prove threefold abundance for \(p>42\) \cite{BWX}.
A recent preprint of OpenAI treats numerical dimension one for
\(p>3\) \cite{OAIlog}. In characteristic three, our semiampleness
conclusion requires \eqref{eq:theta}. The fundamental group bound
concerns existence of a first pluricanonical section.

Sections~\ref{sec:numerical} and \ref{sec:negative} give the
intersection-theoretic and cohomological arguments. In
Section~\ref{sec:orders} we compute the dimensions on thickenings
and evaluate them on two types of surfaces. The passage from
cohomology on a resolution to a pencil on the original threefold
is carried out in Section~\ref{sec:rr}. Section~\ref{sec:terminal}
treats the case in which the Riemann--Roch coefficient vanishes
for a terminal threefold of maximal nef dimension.

\section{Numerical preliminaries}\label{sec:numerical}

We use \(\equiv\) for numerical equivalence and additive notation for
Cartier divisors. The numerical dimension of a nef divisor \(L\) on
a \(d\)-fold is the largest \(j\) with \(L^jH^{d-j}>0\) for an ample
divisor \(H\). Its nef dimension \(n(L)\) is the dimension of the
image of the nef reduction \cite[Thm.~2.9]{CTX}. We take this
reduction after extension to an uncountable algebraically closed field
when necessary. Cohomology commutes with the field extension, and
global generation of a fixed line bundle descends by faithful flatness.
For each finite \'etale cover considered below one may extend the
given cover along with the variety. Its degree and the dimensions
of its coherent cohomology groups are preserved.

The general fibers of the nef reduction are numerically trivial for
\(L\). Through a very general point, every curve whose image is a
curve has positive \(L\)-degree. In particular, \(n(L)=d=\dim Y\)
means that there is no \(L\)-trivial curve through a very general
point. We will use these characterizations of nef dimension, which
depend only on the numerical class of \(L\). Under a birational
pullback both the numerical triviality on a general fiber and the
positive degrees of curves through a very general point can be
checked on the open set where the map is an isomorphism, by taking
the closures of the corresponding curves. Likewise, on a finite
cover a curve has zero degree for the pullback precisely when its
image has degree zero. A semiample nef divisor has nef dimension and
numerical dimension equal to the dimension of its image. For a
basepoint-free multiple, intersecting pullbacks of hyperplanes from
that image proves the assertion about numerical dimension.

\subsection{An isotropic class and its orthogonal hyperplane}

Fix a very ample divisor \(H\) on \(Y\), and put \(d=\dim Y\). We
use the intersection form
\[
                    q(B,C)=BCH^{d-2}
\]
on \(N^1(Y)_{\RR}\). By the algebraic Hodge index theorem
\cite[Exp.~XIII, Cor.~7.4]{SGA6} its signature
is \((1,\dim N^1(Y)_{\RR}-1)\). The class \(L\) belongs to the
boundary of the component of \(\{q>0\}\) containing \(H\). In
particular, a class in the closure of this component which is
orthogonal to \(L\) is proportional to \(L\).

We recall the equality argument, since we use it for classes which
need not be nef. Rescale \(H\) as a real class so that \(q(H,H)=1\)
in this paragraph. Write \(V=vH+V_0\) and \(L=lH+L_0\), with the
subscripts denoting classes orthogonal to \(H\). Equip \(H^\perp\)
with the positive definite form \(\langle\, ,\,\rangle=-q\).
Then \(l>0\) and \(\|L_0\|=l\). If \(q(V,H)\ge0\) and
\(q(V,V)\ge0\), we have \(v\ge\|V_0\|\) and
\[
  q(V,L)=vl-\langle V_0,L_0\rangle
       \ \ge\ l(v-\|V_0\|)\ \ge\ 0 .
\]
Equality requires \(V_0=(v/l)L_0\), which includes the case
\(V=0\). Thus a further inequality \(q(V,L)\le0\) determines
\(V\) up to a nonnegative scalar. When a divisor is known to be
effective and nonzero, its positive \(H\)-degree determines the
sign of any proportionality constant.

We also use \(L^2\equiv0\) as a codimension-two cycle. Indeed, any
integral surface in \(Y\) occurs with positive multiplicity in a proper
intersection of \(d-2\) sufficiently ample hypersurfaces containing
it. This follows by taking general members of its ideal twisted by a
sufficiently large multiple of \(H\). Nefness makes \(L^2\)
nonnegative on every surface, and its degree on the whole intersection
is zero. In dimension two this is just \(L^2=0\).

\subsection{Numerical equivalence and uniformity in a twist}
We write \(\Pic^\tau(Y)\) for the union of components of the Picard
scheme parametrizing numerically trivial line bundles. It is of
finite type, as the torsion in the N\'eron--Severi group is finite.
After a choice of a \(k\)-point of \(Y\) one may use a rigidified
Poincar\'e bundle on \(Y\times\Pic^\tau(Y)\). Twisting it by a
fixed line bundle, semicontinuity for the projection to
\(\Pic^\tau(Y)\) bounds every cohomology dimension on the resulting
translate. A finite union of translates therefore gives a single
bound. This argument permits twists in all components, including
torsion classes outside the identity component. The assertions
about individual line bundles use the geometric points of the
Picard scheme.

Write \(H\) again for the original integral polarization. A second
consequence of \(L^2\equiv0\) is that for every integer \(j\) and
every numerically trivial \(P\) one has
\begin{equation}\label{eq:affine}
 \chi\bigl(Y,P(tH+jL)\bigr)=a(t)+j\,b(t).
\end{equation}
Here \(a,b\) are rational polynomials depending only on \(H,L,Y\).
Indeed, in Riemann--Roch the Chern character of the line bundle is
the exponential of its first Chern class. After intersection with
the Todd class, all terms involving \(c_1(P)\) or at least two
factors of \(L\) have degree zero. In particular the same
polynomials work for negative \(j\). This observation allows a
family of extension bundles with increasing positive and negative
twists to have only two Hilbert polynomials.

\section{Cohomology of negative powers}\label{sec:negative}

Fix \(Y,L,H\) as above and assume \(n(L)>1\). The cohomology group
in Theorem~\ref{thm:negative} depends on the line bundle representing
the numerical class. Its bound will depend only on a finite type
family once we have addressed the presence or absence of divisors
on the positive ray. Both arguments work in dimension two without
any change of polarization.

\subsection{A numerical ray without an effective class}
Suppose first that the ray \(\RR_{>0}[L]\) contains no nonzero
effective divisor class. Write \(u=\lfloor m/2\rfloor\) and \(v=m-u\).
Set \(A=P(-vL)\) and \(B=\OO_Y(uL)\). A nonzero class
\(\alpha\in H^1(Y,P(-mL))=\Ext^1(B,A)\) gives an extension
\begin{equation}\label{eq:extension}
                 0\longrightarrow A\longrightarrow E
                   \longrightarrow B\longrightarrow0 .
\end{equation}
The extension is locally split since \(B\) is invertible, so \(E\)
is locally free even when its global extension class is nonzero.
The choice of \(u,v\) leaves \(B\otimes A^{-1}\) of numerical
class \(mL\), while \(c_1(E)\) takes just two numerical values. The
strict slope inequality for \(A\subset E\) holds also when \(m=1\)
and \(u=0\), since \(\mu_H(B)-\mu_H(A)=mLH^{d-1}>0\).

\begin{lemma}\label{lem:stable}
The bundle \(E\) is slope-stable with respect to \(H\).
\end{lemma}
\begin{proof}
Suppose a saturated line subsheaf \(\OO_Y(J)\) has slope at least
\(\mu_H(E)\). A saturated rank-one subsheaf of a vector bundle on
smooth \(Y\) is reflexive, so this tests all possible destabilizers.
Since \(\mu_H(A)<\mu_H(E)\), the composite \(\OO_Y(J)\to B\) is
nonzero. It defines an effective divisor \(G\sim uL-J\). If \(G=0\),
the composite is an isomorphism and splits \eqref{eq:extension}.
Thus \(G\ne0\).

Write \(c=c_1(E)\equiv(u-v)L\) and \(V=J-c/2\). The quotient by
\(\OO_Y(J)\) is a rank-one torsion-free sheaf, the ideal of a
subscheme \(Z\) of codimension at least two twisted by
\(\det(E)(-J)\). Indeed its inclusion into its double dual is an
isomorphism in codimension one, and the double dual is an invertible
sheaf on the smooth variety \(Y\). The degree-two Chern class
formula is
\[
       c_2(E)=J(c-J)+[Z]_2 .
\]
The coefficient of an irreducible codimension-two component in
\([Z]_2\) is the length at its generic point. On the other hand
\eqref{eq:extension} gives \(c_2(E)=c_1(A)c_1(B)\equiv0\).
Since \(c^2\equiv0\), completing the square in the preceding
identity and using the slope inequality gives
\[
 q(V,H)\ge0,\qquad q(V,V)=[Z]_2H^{d-2}\ge0,\qquad
 q(V,L)=-q(G,L)\le0 .
\]
Here \([Z]_2\) is the effective codimension-two cycle of \(Z\).
The first two inequalities put \(V\) in the closed positive cone, so
the third forces \(V\) to be proportional to \(L\). Consequently
\(G\equiv (m/2)L-V\) is proportional to \(L\). Its positive degree
against \(H^{d-1}\) puts it on the positive ray, a contradiction.
\end{proof}

The Hilbert polynomial of \(E\) has just two possibilities. By
\eqref{eq:affine} and \eqref{eq:extension} it equals
\(2a(t)+(u-v)b(t)\), with \(u-v\in\{0,-1\}\). By Langer's boundedness
theorem \cite[Thm.~4.2]{Lan}, all these \(E\) form a bounded
family. Hence \(\dim\Ext^1(E,E)=h^1(Y,E^\vee\otimes E)\) is
uniformly bounded. For this last assertion one can take the
locally free locus of a flat bounded family. Its complement in the
parameter scheme is closed by properness of \(Y\), and the
endomorphism bundle over this locus has bounded first cohomology
by semicontinuity.

It remains to bound the dimension of the space that produced \(E\).
There are no maps \(A\to B\), since such a map would give a section
on the positive numerical ray. Applying \(\Hom(A,-)\) to
\eqref{eq:extension} gives \(\Hom(A,E)=k\). Next apply
\(\Hom(-,E)\) and \(\Hom(B,-)\) to the same extension. The
relevant segments are
\[
\begin{gathered}
 \Hom(E,E)\longrightarrow\Hom(A,E)\longrightarrow\Ext^1(B,E)
                 \longrightarrow\Ext^1(E,E),\\
 \Hom(B,B)\xrightarrow{\ \partial\ }\Ext^1(B,A)
                 \longrightarrow\Ext^1(B,E).
\end{gathered}
\]
The identity of \(E\) restricts to the inclusion of \(A\) in the
first sequence, and \(\partial(1_B)=\alpha\) up to the choice of
sign for the connecting map. Thus all directions in
\(\Ext^1(B,A)/k\alpha\) inject into \(\Ext^1(E,E)\). A single
nonzero class suffices to bound the entire cohomology group for a
given \(m,P\), since
\[
                     h^1(Y,P(-mL))\le1+\dim\Ext^1(E,E).
\]
When the group is zero the uniform bound holds directly.

\subsection{A numerical ray containing an effective divisor}
Take a nonzero effective divisor \(G\equiv cL\) with \(c>0\).
On a connected component of its support, retain the corresponding
part of \(G\) and divide its coefficients by their greatest common
divisor. This gives an effective Cartier divisor \(T=\sum n_iS_i\)
with connected support and \(\gcd_i n_i=1\). We keep the scheme
structure with these multiplicities. The discarded components are
disjoint from \(T\), so on a curve in its support the degree of \(T\)
equals that of \(G\) divided by the common divisor of the retained
multiplicities. On other curves its degree is nonnegative by
effectivity. Thus \(T\) is nef. Each
component of \(G\) is \(q\)-orthogonal to \(L\), because
\(q(G,L)=0\) is a sum of nonnegative terms. The index theorem
therefore gives
\begin{equation}\label{eq:proportional}
                       aL\equiv bT,\qquad a,b\in\mathbb Z_{>0}.
\end{equation}
The proportionality factor is rational by intersecting with \(H^{d-1}\).
Furthermore \(T|_{S_i}\equiv0\) for every \(i\). Indeed
\(\sum_i n_iTS_iH^{d-2}=0\) and all summands are nonnegative.
Any curve on \(S_i\) may be included in a complete intersection
curve of large multiples of \(H|_{S_i}\). It occurs with positive
multiplicity and every residual curve has nonnegative \(T\)-degree.
This also applies when \(S_i\) is singular. Numerical triviality
of a line bundle on a thickening of \(T\) will mean that it has
degree zero on every integral curve in the reduced support.

\begin{lemma}\label{lem:primitive}
Every nonzero section of a numerically trivial line bundle on \(T\)
generates it everywhere.
\end{lemma}
\begin{proof}
Cut \(Y\) by general sufficiently ample hyperplanes to a smooth
surface \(S\). Put \(C=T|_S=\sum_i n_iC_i\). The \(C_i\) are
integral, their intersection graph is connected and \(C C_i=0\).
For connectedness, any two meeting components of \(T\) intersect in
codimension two in \(Y\), and this intersection meets the general
surface. A given nonzero section on \(T\) remains nonzero after the
cuts. At each cut by \(H'\), the kernel on sections is
\(H^0(M(-H'))\) on the current Cartier cycle, and this vanishes for
sufficiently ample \(H'\) by Cohen--Macaulay duality and Serre
vanishing. If \(d=2\), take \(S=Y\).

For a proper nonzero subcycle \(A=\sum_i u_i C_i\) of \(C\), expansion
using \(C C_i=0\) gives
\begin{equation}\label{eq:connected}
 A(C-A)=\sum_{i<j}n_i n_j(C_iC_j)
           \left(\frac{u_i}{n_i}-\frac{u_j}{n_j}\right)^2>0 .
\end{equation}
To see the identity, substitute
\(n_i C_i^2=-\sum_{j\ne i}n_j C_iC_j\) in \(-A^2=A(C-A)\).
The coefficients of \(C_iC_j\) for \(i<j\) become
\(u_i^2 n_j/n_i+u_j^2 n_i/n_j-2u_i u_j\). All are
nonnegative. Equality along every edge of the connected graph
propagates \(u_i/n_i\) across the graph. If their common value is
\(\lambda\), then \(\lambda n_i\) is integral for every \(i\).
B\'ezout's identity for the \(n_i\) gives \(\lambda\in\mathbb Z\),
contrary to \(0<A<C\).

For a nonzero section on \(C\), let \(A\) be its cycle of generic
vanishing, with the order on each component truncated at \(n_i\).
The section vanishes on \(A\), since a Cartier curve on a smooth
surface has no embedded points. Removing \(A\) gives a section on
\(C-A\), twisted by \(-A\), which is nonzero on each remaining
reduced component. Taking degrees with their multiplicities gives
\(-A(C-A)\ge0\). Thus \(A=0\) by \eqref{eq:connected}.

For the division just used, let \(M\) denote the given line bundle
on \(C\). For \(0<A<C\) the ideals of \(A\) and \(C\) in the smooth
surface give the exact sequence
\[
 0\longrightarrow M|_{C-A}(-A)\longrightarrow M
     \longrightarrow M|_A\longrightarrow0 .
\]
At the generic point of \(C_i\) the orders are computed in the
discrete valuation ring of the surface. The image on \(A\) vanishes
at all its associated points and therefore vanishes everywhere.
At a component with \(u_i<n_i\) the divided section has order
zero. Its degree there is \(-A C_i\), since \(M\) has degree zero.
Summing these degrees with the remaining multiplicities is exactly
the inequality used above. If \(A=C\), the original section is
already zero, because \(C\) too has no embedded points.

The original section is consequently nonzero on every \(S_i\).
On an integral projective variety a nonzero section of a numerically
trivial line bundle has empty zero divisor, since any nonzero
effective Cartier divisor has positive degree against an ample class.
The section generates on all reduced components, hence on \(T\) by
Nakayama's lemma.
\end{proof}

In particular, \(H^0(T,\OO_T)=k\). Every nonzero element is invertible
by Lemma~\ref{lem:primitive}, and this algebra is finite-dimensional
over \(k\). It follows also that \(h^0(T,M)\le1\) for every
numerically trivial \(M\).

\subsection{A moving criterion on a thickened divisor}
We include the order-one case of the Mumford--Totaro moving
criterion \cite[Lem.~4.1]{Tot}. The fact that it applies to a
nonreduced Cartier divisor is important here.

\begin{lemma}\label{lem:moving}
Let \(B\ne0\) be an effective Cartier divisor on a smooth projective
variety in characteristic \(p>0\). If
\(\OO_Y(B)|_B\simeq\OO_B\), two sections generate
\(\OO_Y(p^aB)\) for some \(0\le a\le h^1(Y,\OO_Y)\).
\end{lemma}
\begin{proof}
Choose a generator of \(\OO_Y(B)|_B\). View \(\OO_Y(B)\) as the
subsheaf of rational functions with poles bounded by \(B\). On an
affine cover lift the generator to rational functions \(u_i\),
using the quotient \(\OO_Y(B)/\OO_Y\simeq\OO_Y(B)|_B\). Their
differences are regular on overlaps and represent a class
\(\alpha\in H^1(Y,\OO_Y)\). If \(z_i\) defines \(B\) locally,
then \(z_i u_i\) is a unit along the support of \(B\).

Let \(g=h^1(Y,\OO_Y)\). The \(g+1\) classes
\(\alpha,F^*\alpha,\ldots,(F^*)^g\alpha\) are linearly dependent
over \(k\), even though \(F^*\) is only semilinear. Choose
coefficients for a relation and let \(a\) be the largest index
with nonzero coefficient. The additive polynomial
\[
                       U(x)=\sum_{j=0}^a c_j x^{p^j}
\]
then has the property that \(U(u_i)-U(u_j)\) is a coboundary of
regular functions. Subtracting these local regular functions from
\(U(u_i)\) produces one rational function \(f\) on \(Y\). Along
\(B\), the element \(z_i^{p^a}f\) reduces to
\(c_a(z_i u_i)^{p^a}\) modulo \(z_i\), hence is a unit there.
Away from \(B\), \(f\) is regular. As sections of
\(\OO_Y(p^aB)\), the function \(1\) generates off \(B\), and \(f\)
generates on its support.
\end{proof}

\begin{lemma}\label{lem:thick}
Let \(Q\) be a line bundle on \(Y\) with \(Q|_T\equiv0\). If \(T\)
is not semiample, then for every integer \(\ell\ge1\),
\[
                       h^0(\ell T,Q|_{\ell T})
                           \le \lfloor\log_2(\ell+1)\rfloor .
\]
\end{lemma}
\begin{proof}
Write \(I=\OO_Y(-T)\). The filtration of \(\OO_{\ell T}\) by
\(I^i/I^\ell\) gives a decreasing filtration \(\mathcal V_i\) on
\(H^0(\ell T,Q|_{\ell T})\). Explicitly,
\[
 \mathcal V_i =
 H^0\bigl((\ell-i)T,Q(-iT)|_{(\ell-i)T}\bigr),\qquad
                  0\le i<\ell,\qquad \mathcal V_\ell=0 .
\]
The inclusion into the original space is multiplication by a local
equation of \(iT\), with the transition factors supplied by
\(\OO_Y(-iT)\). The restriction to \(T\) has kernel
\(\mathcal V_{i+1}\), so the \(i\)-th graded piece embeds in
\(H^0(T,Q(-iT)|_T)\). By Lemma~\ref{lem:primitive} its dimension
is at most one. A representative with nonzero restriction generates
on \(T\), hence on \((\ell-i)T\) by Nakayama's lemma. Conversely a
trivialization on \((\ell-i)T\) restricts to a generator on \(T\).
We obtain the exact criterion
\begin{equation}\label{eq:layer}
 \dim(\mathcal V_i/\mathcal V_{i+1})=1
 \quad\Longleftrightarrow\quad
 Q(-iT)|_{(\ell-i)T}\simeq\OO_{(\ell-i)T}.
\end{equation}

Suppose two nonzero pieces have remaining thicknesses \(t>t'>0\).
Restrict the two resulting trivial line bundles to \(t'T\) and take
their quotient. This gives
\[
                  \OO_Y\bigl((t-t')T\bigr)|_{t'T}\simeq\OO_{t'T}.
\]
If \(t-t'\le t'\), the effective Cartier divisor \(D'=(t-t')T\)
therefore has trivial normal bundle on \(D'\) itself.
Lemma~\ref{lem:moving} makes \(D'\), and hence \(T\), semiample.
Thus \(t\ge 2t'+1\). If the contributing thicknesses in increasing
order are \(t_1,\ldots,t_s\), induction gives \(t_j\ge2^j-1\).
Since \(t_s\le\ell\), this proves the asserted bound, including
when the filtration has no nonzero graded pieces.
\end{proof}

\begin{proof}[Completion of the proof of Theorem~\ref{thm:negative}]
If \(T\) were semiample, its numerical dimension one would give a
morphism to a curve, and \eqref{eq:proportional} would give \(n(L)=1\).
Write \(m=aj+e\), where \(0\le e<a\), and set
\[
             Q=P\otimes\OO_Y(jbT-jaL-eL).
\]
For each \(e\), these bundles lie in a fixed translate of
\(\Pic^\tau(Y)\), the finite-type part parametrizing numerically
trivial line bundles \cite[Exp.~XIII, \S4]{SGA6}. By semicontinuity \(h^1(Y,Q)\) is bounded
uniformly in \(j,e,P\). As \(Q|_T\equiv0\) and
\(Q(-jbT)=P(-mL)\), the restriction sequence gives, for \(j\ge1\),
\[
             h^1(Y,P(-mL))\le h^1(Y,Q)+\lfloor\log_2(jb+1)\rfloor .
\]
For \(j=0\) the same semicontinuity bound applies directly.
Since \(jb+1\le\max(1,b/a)(m+1)\), the change of scale adds only
a constant depending on the chosen representative of the ray.
Together with the case of a ray without an effective divisor this
proves the theorem.
\end{proof}

\section{Orders on thickenings and sharpness}\label{sec:orders}

\subsection{Counting sections with a prescribed order}
Let \(T\) be the connected primitive divisor constructed in
Section~\ref{sec:negative}, and continue to assume \(n(T)>1\).
Write \(r_t\) for the order of \(\OO_Y(T)|_{tT}\) in \(\Pic(tT)\),
with \(r_t=\infty\) if it has infinite order. These orders record
triviality on the nonreduced scheme \(tT\). Knowledge of its
restriction to \(T_{\rm red}\) alone does not determine \(r_t\).
We agree that \(\infty\) divides an integer precisely when the
integer is zero. With this convention \eqref{eq:layer}, for
\(Q=\OO_Y\) and \(t=\ell-i\), reads
\begin{equation}\label{eq:count}
 h^0(\ell T,\OO_{\ell T})
       =\#\{\,1\le t\le\ell\mid r_t\text{ divides }\ell-t\,\}.
\end{equation}
In particular \(t=\ell\) always contributes. It accounts for the
constant functions. Any other contributing value records a
function whose restriction to \(T\) is zero.

\begin{proposition}\label{prop:orders}
If \(r_1=\infty\), then \(h^0(\ell T,Q|_{\ell T})\le1\) for
every \(\ell\ge1\) and every \(Q\) with \(Q|_T\equiv0\).
If \(e=r_1<\infty\), then every \(r_t\) is finite and
\begin{equation}\label{eq:orderbounds}
       r_s\mid r_t\quad(s\le t),\qquad
       t<r_t,\qquad r_t\mid e\,p^{\lceil\log_p t\rceil}.
\end{equation}
In the latter case there is a sequence \(t_j\to\infty\) for which
\[
 h^1(Y,\OO_Y(-t_jT))\ \ge\ j-1\
          \ge\frac{\log t_j}{\log(1+ep)} .
\]
\end{proposition}
\begin{proof}
If two different thicknesses contribute for a twist \(Q\), their
quotient, restricted to \(T\), trivializes a positive power of
\(\OO_Y(T)|_T\). This proves the infinite-order assertion. When
\(e<\infty\), choose local frames of \(\OO_Y(eT)\) on \(tT\)
lifting the same trivialization on \(T\). They exist locally since
an element which lifts a unit modulo a nilpotent ideal is a unit.
Their transition functions are \(1+u\), with \(u\) in the ideal
of \(T\) in \(tT\). That ideal has \(t\)-th power zero. Raising
the transition functions to \(p^b\), where \(p^b\ge t\), makes
them all equal to one. This proves finiteness and the divisibility
on the right in \eqref{eq:orderbounds}. The divisibility between
orders is given by restriction. If \(r_t\le t\), the line bundle
\(\OO_Y(r_tT)\) is trivial on \(r_tT\), so Lemma~\ref{lem:moving}
would make \(T\) semiample. This proves the strict inequality.

Starting at \(t_1=1\), put \(t_{j+1}=t_j+r_{t_j}\). For \(i\le j\)
the difference \(t_j-t_i\) is a sum of orders divisible by
\(r_{t_i}\). Thus every \(t_i\) contributes in \eqref{eq:count}
at thickness \(t_j\). In the restriction sequence
\[
  k=H^0(Y,\OO_Y)\longrightarrow H^0(t_jT,\OO_{t_jT})
                  \longrightarrow H^1(Y,\OO_Y(-t_jT))
\]
the first arrow has rank one. This gives the first lower bound.
Finally \eqref{eq:orderbounds} gives \(r_t\le ep t\), so
\(t_j\le(1+ep)^{j-1}\). The orders are positive and this sequence
is strictly increasing, proving the claim.
\end{proof}

For a numerical ray represented by \(aL\equiv bT\), the infinite-order
case gives a uniform \(O(1)\) bound for \(h^1(Y,P(-mL))\), by the
same restriction sequence used in Theorem~\ref{thm:negative}.
There is a converse for a bound uniform in the twists. If \(r_1\)
is finite, start at \(t_1=b\) and define
\[
          t_{j+1}=t_j+\operatorname{lcm}(b,r_{t_j}),\qquad
          m_j=a t_j/b .
\]
All \(t_j\) are multiples of \(b\) and again the preceding
thicknesses contribute at \(t_j\). The line bundles
\(P_j=\OO_Y(m_jL-t_jT)\) are numerically trivial. It follows that
\(h^1(Y,P_j(-m_jL))\ge j-1\), with
\(t_j\le b(1+bep)^{j-1}\). Thus in the finite-order case on an
effective ray, one cannot have a bound independent of both the
multiple and the twist. For \(L=T\) the trivial twist already
suffices.

\subsection{The calculation on Totaro's rational surfaces}
Choose the pair \((S,C)\) constructed in \cite[\S\S5--6]{Tot}
in characteristic \(p\), over the algebraic closure of the ground
field. We use two specific properties of this construction. The
surface is a blowup of \(\mathbb P^1\times\mathbb P^1\), and \(C\)
is a smooth genus-two curve with \(C^2=0\) whose normal bundle
has order \(p\). Moreover, the induction in
\cite[Lem.~5.2 and proof of Thm.~6.1]{Tot} shows that
\begin{equation}\label{eq:totaro}
 \OO_S(p^{a+1}C)|_{(p^a+1)C}\ \text{ is nontrivial for every }a\ge0 .
\end{equation}
This last statement is the specific input about higher thickenings.
Order \(p\) on the curve by itself only gives the upper divisibility
in \eqref{eq:orderbounds}.

\begin{proof}[Proof of Theorem~\ref{thm:example}]
The divisor \(C\) is nef and has numerical dimension one. Its
different positive multiples have no moving part by
\cite[Thm.~6.1]{Tot}. We verify \(n(C)=2\). If the nef reduction
had one-dimensional image, we could resolve its graph to obtain a
smooth rational surface \(W\) mapping to a curve. The pullback of
\(C\) and a general fiber \(G\) would be nonzero nef isotropic
classes of intersection zero. The surface index theorem makes
them proportional, with rational proportionality factor. On a
smooth projective rational surface numerical and rational linear
equivalence agree after tensoring with \(\QQ\), as follows also
by resolving a birational parametrization by point blowups.
Thus a positive multiple of the pullback of \(C\) would be
linearly equivalent to the pullback of a positive-degree divisor
on the base. A sufficiently divisible multiple would be generated
by global sections. Global sections descend under the birational
morphism to \(S\), and a base point on \(S\) would remain a base
point above it. This contradicts the construction. This argument
can equally be made after extending to an uncountable algebraically
closed field, since \(h^0\) of each multiple commutes with extension.

Put \(k(t)=\lceil\log_p t\rceil\). We claim that the order on every
thickening is
\begin{equation}\label{eq:totorder}
                         r_t=p^{k(t)+1}.
\end{equation}
This holds for \(t=1\). If \(k=k(t)\ge1\), then
\(p^{k-1}+1\le t\le p^k\). By \eqref{eq:totaro} with \(a=k-1\),
the power \(p^k\) fails to trivialize on \(tC\). On the other
hand \(r_t\mid p^{k+1}\) by \eqref{eq:orderbounds}. These two
facts give \eqref{eq:totorder}.

Because \(H^1(S,\OO_S)=0\), the restriction sequence computes
the dimension for every \(m\ge1\) as
\begin{equation}\label{eq:exactexample}
 h^1(S,\OO_S(-mC))
    =\#\{\,1\le t\le m\mid p^{k(t)+1}\text{ divides }m-t\,\}-1 .
\end{equation}
If \(m=p^a\), a contribution with \(t<m\) is impossible. Indeed,
if \(r_t\le m\), it divides \(m\), and divisibility of \(m-t\)
would give \(r_t\mid t\) despite \(r_t>t\). If \(r_t>m\), the
positive integer \(m-t\) is already too small. Formula
\eqref{eq:exactexample} therefore gives zero. This recovers
the constant-function assertion for \(p\)-power thickenings in
\cite[Lem.~5.2, \(j=0\)]{Tot}. The intervening thicknesses give
the positive values of the cohomology group.

For general \(m\), suppose \(t'<t\) both contribute. Since
\(r_{t'}\mid r_t\), \(t-t'\) is a positive multiple of
\(p^{k(t')+1}\). Hence \(t>p^{k(t')+1}\) and
\(k(t)\ge k(t')+2\). These integers lie between zero and
\(\lceil\log_p m\rceil\), giving
\[
 h^1(S,\OO_S(-mC))\le
             \left\lfloor\frac{\lceil\log_p m\rceil}{2}\right\rfloor .
\]
To attain the limiting value, take \(t_1=1\) and
\(t_{j+1}=t_j+p^{k(t_j)+1}\) as in Proposition~\ref{prop:orders}.
The inequalities
\[
       p^{k(t_j)+1}<t_{j+1}
          \le p^{k(t_j)}+p^{k(t_j)+1}\le p^{k(t_j)+2}
\]
give \(k(t_j)=2(j-1)\). The preceding upper bound and the lower
bound \(j-1\) coincide at every \(t_j\). Dividing by
\(\log_p t_j=2(j-1)+O(1)\) gives the stated limsup.

Finally take \(S\times\mathbb P^1\) with the pullback of \(C\).
Projection to \(S\) is its nef reduction. A curve through a very
general point with nonconstant projection to \(S\) has positive
degree, whereas each projective-line fiber has degree zero.
The projection formula and \(H^1(\mathbb P^1,\OO)=0\) preserve
all the cohomology dimensions just computed.
\end{proof}

In characteristic three the first attaining thicknesses \(t_j\)
are \(1,4,31,274\). Their first cohomology dimensions are
\(0,1,2,3\), respectively. At \(3,9,27,81,\ldots\) the dimension
is always zero. The oscillation concerns negative multiples of an
ordinary nef divisor and already occurs on a rational surface.

\begin{corollary}\label{cor:average}
For the surface and curve of Theorem~\ref{thm:example}, the mean
over the first \(p^a\) multiples is
\[
 \frac{1}{p^a}\sum_{m=1}^{p^a}h^1(S,\OO_S(-mC))
                   =\frac{p-1}{p^2}(a-1)\qquad(a\ge1).
\]
\end{corollary}
\begin{proof}
Put \(N=p^a\) and sum \eqref{eq:exactexample} over \(m\le N\).
The contribution \(t=m\) cancels the subtracted one at every
\(m\). For a fixed \(t\), the remaining contributing multiples
are \(t+r_t,t+2r_t,\ldots\), up to \(N\). The sum is therefore
\(\sum_{t=1}^N\lfloor (N-t)/r_t\rfloor\).
If \(k(t)\ge a\), the summand is zero. If \(k(t)<a\), then
\(0<t<r_t\) and \(r_t\mid N\), so the summand is \(N/r_t-1\).
There is one value \(t=1\) with \(k(t)=0\) and there are
\(p^i-p^{i-1}\) values with \(k(t)=i\) for \(1\le i<a\).
The total is
\[
 \frac{N}{p}-1+
 \sum_{i=1}^{a-1}(p^i-p^{i-1})
                \left(\frac{N}{p^{i+1}}-1\right)
       =N(a-1)\frac{p-1}{p^2},
\]
using \(N/p=p^{a-1}\). Division by \(N\) proves the formula.
\end{proof}

Thus the values at the endpoints \(m=p^a\) all vanish, while the
mean up to \(N=p^a\) grows linearly in \(\log_p N\).
For evaluating an individual \(m\), \eqref{eq:exactexample} also
requires only one test per possible \(k\). Indeed, a contributing
\(t\) with \(k(t)=k\) must be the least nonnegative residue of
\(m\) modulo \(p^{k+1}\). It remains to test whether that residue
lies in \((p^{k-1},p^k]\) for \(k\ge1\), or equals one for \(k=0\).

\subsection{A bounded effective example}
Let \(E\) be an elliptic curve over an algebraically closed field
of characteristic \(p\) with a line bundle \(M\in\Pic^0(E)\) of
infinite order. Such a pair exists, for instance by taking a
constant elliptic curve over the algebraic closure of its function
field and the point given by its generic point. On
\(\pi:S=\mathbb P_E(\OO_E\oplus M)\to E\) use the convention of
one-dimensional quotients and put \(L=\OO_S(1)\). Then \(L^2=0\)
and \(L\) has degree one on a fiber. For a horizontal integral
curve, the tautological quotient on its normalization receives a
nonzero map from a degree-zero line bundle, one of the two summands
of the pulled-back bundle. Thus \(L\) is nef.

The only integral curves of \(L\)-degree zero are the two sections
defined by the summands. Indeed, a horizontal divisor has line
bundle \(L^b\otimes\pi^*Q\) with \(b>0\), and its \(L\)-degree
is \(\deg Q\). For \(\deg Q=0\) its space of sections is
\(\bigoplus_{i=0}^b H^0(E,Q\otimes M^i)\). At most one summand
is nonzero. The resulting fiberwise monomial vanishes only on the
two distinguished sections. It follows that \(n(L)=2\). Each
distinguished section has normal bundle \(M\) or \(M^{-1}\).

All numerically trivial twists on \(S\) are of the form \(\pi^*Q\)
with \(Q\in\Pic^0(E)\). For \(m\ge2\), relative duality and
\(\omega_{S/E}=L^{-2}\otimes\pi^*M\) give
\[
       R^1\pi_*L^{-m}=\bigoplus_{i=1}^{m-1}M^{-i}.
\]
Here \(\pi_*L^{-m}=0\) for \(m>0\), and \(R^1\pi_*L^{-1}=0\)
by fiber cohomology. The Leray sequence therefore yields
\[
 h^1(S,\pi^*Q\otimes L^{-m})
       =\#\{\,1\le i<m\mid Q\simeq M^i\,\}\le1
\]
for every \(m\ge1\). As \(Q\) varies, the uniform bound is
attained for each \(m\ge2\). For the trivial twist the group
vanishes at every \(m\).

\section{A Riemann--Roch criterion on threefolds}\label{sec:rr}

\subsection{From a pencil to the nef reduction}
For a general nef line bundle, numerical proportionality to a
semiample divisor need not imply semiampleness of the line bundle
itself. It does determine the curves on which the degree is zero.
For the adjoint divisor \(D\), this numerical conclusion permits
the application of the nef-dimension-one case of log abundance.

\begin{lemma}\label{lem:pencil}
Let \(M\) be a nef Cartier divisor of numerical dimension one on a
normal projective threefold. If some \(|jM|\) contains a pencil,
then \(n(M)=1\).
\end{lemma}
\begin{proof}
Resolve the graph of the pencil \cite{CP} and take its Stein factorization to
obtain a smooth projective model \(W\) and a morphism \(f:W\to C\)
to a smooth curve. On \(W\) the pullback \(B\) of \(jM\) is linearly
equivalent to \(f^*A+E\), where \(\deg A>0\) and \(E\ge0\).
For an ample divisor \(H\) on \(W\), \(0=B^2H=Bf^*AH+BEH\).
Both summands are nonnegative. The two nonzero nef classes \(B\)
and \(f^*A\) are isotropic and orthogonal for the index form
on \(W\), so they are proportional. Thus their nef dimension is
one, which descends to \(M\).
\end{proof}

Here \(f^*A\) comes from the moving part of the original
two-dimensional vector space of sections. The common zero divisor
on the resolved graph accounts for \(E\), so no assumption about
the absence of fixed components is needed. The nonnegativity of
\(BEH\) follows by restricting the nef divisor \(B\) to the
effective one-cycle \(EH\), for a general representative of a
multiple of \(H\). Orthogonality then results from the single
equality \(B^2H=0\).

\subsection{Computing the coefficient and pushing sections down}
\begin{proof}[Proof of Theorem~\ref{thm:adjoint}]
Take an integer \(r>0\) such that \(rD\) is Cartier and \(r\Delta\)
is integral. Set \(L=\rho^*(rD)\) and
\(\Theta=\rho^*D\cdot(K_Y^2+c_2(T_Y))\). The divisor \(L\) is nef
and has numerical dimension one. For example, if \(A\) is ample on
\(X\) and \(H\) is ample on \(Y\), then \(b\rho^*A-H\) is effective
up to linear equivalence for some \(b>0\), whence
\(0\le L^2H\le bL^2\rho^*A=0\). Also \(L(\rho^*A)^2>0\).
The nef dimension is invariant under the birational pullback.
If \(n(D)=1\), Witaszek's nef-dimension-one theorem
\cite[Prop.~4.5 in the preprint]{Wit} gives semiampleness.

Suppose \(n(D)>1\). To compute the coefficient, the degree-one and
degree-two parts of the Todd class of \(Y\) are
\(-K_Y/2\) and \((K_Y^2+c_2(T_Y))/12\), respectively. The Chern
character of \(\OO_Y(-mL)\) has linear term \(-mL\). Terms involving
\(m^2\) and \(m^3\) have zero degree since \(L^2\equiv0\). Thus
\[
 \chi(Y,\OO_Y(-mL))=\chi(Y,\OO_Y)
                    -\frac{m}{12}L\cdot(K_Y^2+c_2(T_Y)).
\]
Serre duality reverses the sign of this Euler characteristic in
dimension three. Expanding the Euler characteristic of \(K_Y+mL\)
and retaining the two nonnegative terms \(h^1\) and \(h^3\) as
lower bounds of zero gives
\begin{align}
 \chi(Y,\OO_Y(K_Y+mL))&=\frac{mr}{12}\Theta-\chi(Y,\OO_Y),\label{eq:rr}\\
 h^0(Y,K_Y+mL)&\ge \frac{mr}{12}\Theta-\chi(Y,\OO_Y)-h^1(Y,-mL).
                                                               \label{eq:growth}
\end{align}
The error term in \eqref{eq:growth} is \(h^2(Y,K_Y+mL)=h^1(Y,-mL)\).
Theorem~\ref{thm:negative} bounds the final term of \eqref{eq:growth}
by \(O(\log(m+1))\). Thus \(\Theta>0\) supplies two independent
sections of \(K_Y+mL\) for all sufficiently large \(m\).

Choose compatible canonical divisors on \(X\) and \(Y\). Inspection
at the strict transform of every prime divisor of \(X\) sends these
sections injectively into \(H^0(X,\OO_X(K_X+mrD))\).
For clarity, if \(G\) is an integral Weil divisor on the normal
variety \(X\), the sections of \(\OO_X(G)\) are the rational
functions \(s\) such that \(\operatorname{div}(s)+G\ge0\), together
with zero. A section upstairs satisfies these inequalities at all
strict transforms, where the coefficients of \(K_X+mrD\) agree
with those of \(K_Y+mL\). This proves the claimed injection and
keeps the two sections independent in the common function field.

Write their images as \(s_0,s_1\). The two functions \(s_0^r\)
and \(s_0^{r-1}s_1\) are independent as their ratio is the original
nonconstant ratio. Both satisfy the divisorial inequalities for
\(r(K_X+mrD)\). Adding the effective integral divisor \(r\Delta\)
therefore gives two sections of the Cartier divisor
\[
                  r(K_X+mrD)+r\Delta=(mr+1)rD .
\]
Lemma~\ref{lem:pencil} now gives \(n(D)=1\), contradicting the
assumption. The construction uses divisorial sheaves on \(X\) before
the last step, so it imposes no Cartier assumption on \(K_X\) alone.
\end{proof}

\subsection{Two product calculations}
Consider \(Y=S\times B\) with \(S\) a smooth projective surface
with trivial canonical bundle and \(B\) a smooth curve of genus
\(g\ge2\). Take \(\Delta=0\) and \(D=K_Y=\operatorname{pr}_B^*K_B\).
The tangent bundle of a product is a direct sum of pullbacks.
Since \(c_1(T_S)=0\), its second Chern class on \(Y\) is the
pullback of \(c_2(T_S)\). We obtain
\begin{equation}\label{eq:products}
 \nu(D)=n(D)=1,\qquad
 D\cdot(K_Y^2+c_2(T_Y))=(2g-2)\deg c_2(T_S).
\end{equation}
For a K3 surface, the surface Riemann--Roch formula and
\(\chi(\OO_S)=2\) give \(\deg c_2(T_S)=24\). For an abelian
surface the tangent bundle is trivial, giving degree zero.
In both cases \(D\) is semiample, being the pullback of the
canonical bundle of \(B\). Thus the strict sign in
Theorem~\ref{thm:adjoint} is sufficient for semiampleness, and
even the zero value can occur for a semiample canonical bundle.
At zero, estimate \eqref{eq:growth} loses its linear term. The
next section treats this value under the additional hypotheses of
Theorem~\ref{thm:terminal}.

\section{The terminal case of maximal nef dimension}\label{sec:terminal}

Keep the notation of Theorem~\ref{thm:terminal}. Write
\(P=\rho^*K_X\), choose a very ample Cartier divisor \(A\) on \(X\),
and set \(\gamma=\rho^*A\cdot P\). The terminal singularities are
isolated. In \(K_Y=P+E\), every exceptional component maps to a point.
It follows that
\begin{equation}\label{eq:zero}
         P^2\equiv0,\qquad K_Y\gamma=0,\qquad K_Y^2P=0.
\end{equation}
In particular, Theorem~\ref{thm:adjoint} gives \(P c_2(T_Y)\le0\),
since a semiample divisor of numerical dimension one has nef dimension
one. We establish the other inequality and the bound on covers using
the same slope.

\subsection{Slopes for a product of two nef divisors}
For a torsion-free sheaf \(U\) on \(Y\) set
\[
       \deg_\gamma U=c_1(\det U)\cdot\gamma,\qquad
       \mu_\gamma(U)=\frac{\deg_\gamma U}{\operatorname{rk} U}.
\]
The curve class \(\gamma\) is nonzero since
\(\rho^*A\cdot\gamma=K_XA^2>0\). A prime divisor has nonnegative
intersection with \(\gamma\), by restricting the two nef factors
to a resolution of that divisor. Saturating a subsheaf can only
increase its degree. Degrees, ranks and filtrations by saturated
subsheaves can therefore be computed on a big open subset, that
is, an open set whose complement has codimension at least two.

We recall the connection calculation needed below. Denote absolute
Frobenius by \(F\). On the locally free locus of a sheaf \(U\),
\(F^*U\) carries the canonical connection
\(\nabla(a\otimes u)=da\otimes u\). For a saturated subsheaf
\(J\subset F^*U\), composing \(\nabla\) with the projection
defines an \(\OO_Y\)-linear map on the common locally free locus,
\begin{equation}\label{eq:sff}
       J\longrightarrow (F^*U/J)\otimes\Omega_Y^1 .
\end{equation}
If it vanishes, \(J\) descends generically. In fact, after choosing
a basis of \(U\) at the function field \(K=k(Y)\), a chart of the
Grassmannian represents \(J_K\) by the rows of a matrix
\((I\mid M)\). Horizontality forces \(dM=0\), since the first
block is constant and the derivative of a row must belong to the
same row space. The kernel of \(d:K\to\Omega^1_{K/k}\) is \(K^p\)
by a separating transcendence basis and the perfectness of \(k\).
Taking \(p\)-th roots of the entries gives a subspace of \(U_K\).
Saturate the corresponding subsheaf in \(U\). At each
codimension-one point the quotient is free over a discrete
valuation ring, so Frobenius pullback preserves its saturation
there. The descended sheaf consequently has slope
\(\mu_\gamma(J)/p\). In particular, if \(U\) is semistable and
\(J\) destabilizes \(F^*U\), map \eqref{eq:sff} is nonzero.

\begin{lemma}\label{lem:tangent}
The tangent bundle \(T_Y\) is strongly slope-semistable of slope zero
with respect to \(\gamma\).
\end{lemma}
\begin{proof}
We give the rank argument for small characteristic. We use the
foliation argument of Xu--Zhang \cite[\S2]{XZ} and the rank-one slope
computations in \cite[\S3.2]{OAIt}. Slopes below are taken against
\(\gamma\). The Harder--Narasimhan filtration exists for this rational
nef product. Indeed, degrees of subsheaves of a fixed rank are
bounded above by embedding their determinants in an exterior power
of the ambient sheaf and then in a sum of ample line bundles.
The possible slopes are discrete with bounded denominators.
Slope calculations can be made off a subset of codimension two.
Indeed, an embedding of an exterior power into a sum of
\(\OO_Y(bH)\) bounds the degree of any line subsheaf by \(bH\gamma\).
Clearing the index of \(K_X\) makes every such degree an integer.
Choosing a subsheaf of maximal slope and then maximal rank, and
iterating on torsion-free quotients, gives the stated filtration.
The usual slope rules follow from additivity of degree in codimension
one. In particular a nonzero map requires the minimum slope of
the source to be at most the maximum slope of the target. Dualizing
reverses the signs and the order of the slopes.

Suppose \(T_Y\) is unstable. Let \(\mathcal F\) be its first
Harder--Narasimhan term and write \(Q=T_Y/\mathcal F\). Then
\(\mu(\mathcal F)>0\) and \(\mu_{\max}(Q)<\mu(\mathcal F)\).
We check that \(\mathcal F\) is a height-one foliation. In rank one
it is bracket-closed, and \(\Hom(F^*\mathcal F,Q)=0\) by slopes,
where \(F\) is Frobenius. In rank two, \(Q\) has rank one and
\(\mu(Q)=-2\mu(\mathcal F)\), so the bracket map
\(\bigwedge^2\mathcal F\to Q\) is zero. To check \(p\)-closure it
again suffices to show \(\Hom(F^*\mathcal F,Q)=0\). Indeed,
after bracket closure the assignment taking a derivation \(v\) to
the class of \(v^p\) modulo \(\mathcal F\) is additive and
Frobenius-linear. The other terms in the restricted Lie algebra
formulas belong to \(\mathcal F\). Thus this assignment induces
the indicated linear map from \(F^*\mathcal F\). In rank one its
source has slope \(p\mu(\mathcal F)>\mu_{\max}(Q)\).
In rank two, if
\(F^*\mathcal F\) is semistable, this follows from its positive
slope. Otherwise let \(J,R\) be its two rank-one
Harder--Narasimhan factors in decreasing order. The canonical
connection gives a nonzero map \(J\to R\otimes\Omega_Y^1\).
Indeed, a horizontal destabilizer descends by Cartier descent to a
destabilizer of \(\mathcal F\). Since
\(\mu_{\max}(\Omega_Y^1)=-\mu(Q)\), we obtain
\[
  \mu(J)\le\mu(R)+\mu_{\max}(\Omega_Y^1)=\mu(R)-\mu(Q).
\]
Here \(J\) and \(R\) have rank one, so tensoring by either of
them simply shifts slopes on the common locally free locus. Since
\(\mu(J)>p\mu(\mathcal F)>0\), this yields
\(\mu(R)>\mu(Q)\). Both factors of \(F^*\mathcal F\) have slope
strictly greater than \(\mu(Q)\), as required. These rank-one
comparisons cover \(p=2,3\) as well.

For positive integers \(t\) divisible by the Cartier index, take a
general complete intersection curve in \(X\) of two very ample
multiples of \(A+tK_X\), using the same multiple for both divisors.
Its lift \(C_t\) avoids the singularities of the foliation and the
exceptional locus. After dividing by the square of the chosen
multiple, the intersections \(P C_t\) and \(K_Y C_t\) both equal
\(K_X A^2\), whereas the normalized intersection with the determinant is
\[
 c_1(\mathcal F)\cdot(\rho^*A+tP)^2
     =c_1(\mathcal F)\cdot(\rho^*A)^2+2t\,c_1(\mathcal F)\gamma .
\]
Indeed \(P^2\equiv0\), and the complete intersection of two general
members misses both the isolated singularities on \(X\) and the
codimension-two locus on \(X_{\rm reg}\) where the foliation is
singular. The coefficient of \(t\) is strictly positive. For
\(p=3\) the positivity hypothesis in foliated bend-and-break reads
\(2c_1(\mathcal F)C_t>K_Y C_t\), and the displayed formula ensures
it for \(t\) large. Fix \(r>0\) with \(rK_X\)
Cartier. Langer's bend-and-break inequality for a foliation
\cite[Thm.~2.1]{LanFol} gives a rational curve \(B\) through a
general point of \(C_t\) with
\[
 0\le rP B\le
 \frac{6p\, rP C_t}{(p-1)c_1(\mathcal F)C_t-K_Y C_t}<1
 \qquad(t\gg0).
\]
The integer \(rP B\) is zero. Once \(t\) is fixed large enough,
the general complete intersections sweep out a dense open subset.
One can take a point of such a curve over a very general point of
\(X\), where \(\rho\) is an isomorphism. The rational curve
through it consequently maps to a curve in \(X\) with
\(K_X\)-degree zero, contradicting \(n(K_X)=3\). Thus \(T_Y\), and hence
its dual, is semistable of slope zero.

If a Frobenius pullback of \(T_Y\) is unstable, take the first such
pullback. Let \(G\) be its first Harder--Narasimhan term and \(Q'\)
its quotient. The canonical connection again gives a nonzero
\(G\to Q'\otimes\Omega_Y^1\). If \(Q'\) has rank one, the target
is semistable of slope \(\mu(Q')<\mu(G)\). If \(G\) has rank one,
contraction gives a nonzero \(G\otimes(Q')^\vee\to\Omega_Y^1\), but
the source has minimum slope
\(\mu(G)-\mu_{\max}(Q')>0\). Both cases are impossible.
\end{proof}

The last step uses only the behavior of slopes under a line bundle
twist. In the rank-one quotient case,
\(Q'\otimes\Omega_Y^1\) has all slopes equal to \(\mu(Q')\).
In the rank-one subbundle case, the slopes of
\(G\otimes(Q')^\vee\) are obtained by subtracting the slopes of
\(Q'\) from \(\mu(G)\). The first Frobenius pullback which fails
semistability would therefore contradict \eqref{eq:sff} in either
case.

Apply the Bogomolov inequality for strongly semistable sheaves with
nef polarizations \cite[Thm.~3.2]{Lan}, with ordered factors
\((\rho^*A,P)\), clearing the denominator of \(P\).
The required positive intersection of the ordered factors is
\((\rho^*A)^2P=K_XA^2>0\). For the rank-three tangent bundle the
discriminant is \(6c_2(T_Y)-2K_Y^2\), and the inequality gives
\((6c_2(T_Y)-2K_Y^2)P\ge0\). Together with
\eqref{eq:zero} and the opposite inequality above, this proves
\eqref{eq:boundary}.

\subsection{Two-forms on finite \texorpdfstring{\'etale}{etale} covers}
The same curve class controls the sections of \(\Omega_Y^2\).
For a connected finite \'etale cover, all degrees for the pulled-back
polarization are computed on its smooth source. In particular
\(\pi^*\rho^* A\) is nef and has positive square on each surface
which maps generically finitely to a surface in \(X\).

\begin{lemma}\label{lem:twoforms}
For a connected finite \'etale cover \(\pi:Y'\to Y\), one has
\(h^0(Y',\Omega^2_{Y'})\le3\). Equality gives a nonzero section of
\(2dK_Y\), where \(d=\deg\pi\).
\end{lemma}
\begin{proof}
The bundle \(\Omega^2_Y\simeq T_Y\otimes\omega_Y\) is semistable
of slope zero by Lemma~\ref{lem:tangent} and \eqref{eq:zero}.
Its \'etale pullback is semistable for the pulled-back nef factors.
Indeed, a destabilizing subsheaf pulls back to a destabilizing
subsheaf on a finite \'etale Galois closure, since intersection
degrees scale by the degree of the cover. On the closure the unique
maximal destabilizing term is invariant under deck transformations
and descends, with its inclusion, to \(Y\). This contradicts
semistability downstairs. The argument also applies when \(p\)
divides the degree of the cover.

A line bundle of nonpositive degree against \(\pi^*\gamma\) on
\(Y'\) has at most one independent section. Otherwise its pencil
has degree zero and a moving prime component \(S\) through a very
general point has \((\pi^*P)(\pi^*\rho^*A)S=0\), since the terms
for all effective components are nonnegative. The image of \(S\)
in \(X\) is a surface. Thus on a resolution of \(S\) the pullback of
\(A\) is big and nef. By the surface index theorem the restriction
of \(\pi^*P\) there is numerically trivial. A curve on \(S\)
through the chosen point gives a \(K_X\)-trivial curve through a very
general point of \(X\), a contradiction.

In this argument a moving component can be found by taking the
member of a pencil through a very general point outside its base
locus and fixed divisors. The intersection of the whole member
with \(\pi^*\gamma\) is zero by nefness, so each component has
zero intersection. On a resolution of the component through the
chosen point, the pulled-back class of \(A\) has positive square
by the projection formula. Its orthogonal space is negative
definite, whereas the pulled-back class of \(P\), being nef, has
nonnegative square. That class must therefore vanish numerically.
A general hyperplane curve through the point on the surface has
one-dimensional image in \(X\) and provides the contradiction.

In any semistable bundle of slope zero on \(Y'\), sections independent
over \(k\) are therefore independent at the generic point. To see
this, take the saturation of their image, of rank \(s\). Its
determinant has nonpositive degree. Wedge \(s\) generically independent
sections, then replace any one of them by a further section. All the
resulting wedges are constant multiples of the first. Cramer's rule
expresses the further section as a constant linear combination of the
initial \(s\). Applying this to the rank-three bundle
\(\Omega^2_{Y'}\) gives the bound. If there are three independent
sections, their determinant is a nonzero section of
\(\det\Omega^2_{Y'}=\omega_{Y'}^{\otimes2}\). Its norm is a nonzero
section of \(\omega_Y^{\otimes 2d}\).
\end{proof}

\subsection{The Euler characteristic and the degree of a cover}
\begin{proof}[Completion of the proof of Theorem~\ref{thm:terminal}]
For a smooth projective threefold \(V\), the Hodge--Witt inequalities
give
\[
                    \chi(\OO_V)\le1+h^0(V,\Omega^2_V).
\]
This is the Euler characteristic estimate of \cite[Thm.~4.4 and
\S4.2, Case (3)]{XZ}, valid in all positive characteristics.
For completeness, writing \(h_W^{i,j}\) for the Hodge--Witt numbers,
the alternating sum of \(h_W^{0,j}\) equals \(\chi(\OO_V)\) by
Crew's formula. Here \(h_W^{0,0}=1\), and \(h_W^{0,j}\ge0\).
In first index zero the defining formula is a sum of a slope
number and a nonnegative domino dimension, since terms with
negative first index vanish. Hodge--Witt symmetry for threefolds
and Ekedahl's inequality give
\[
       h_W^{0,2}=h_W^{2,0}\le h^0(V,\Omega^2_V).
\]
Dropping the terms with odd \(j\) gives precisely the inequality
above.
If \(\pi:Y'\to Y\) is as in Lemma~\ref{lem:twoforms},
the tangent bundle on \(Y'\) is \(\pi^*T_Y\). Its Todd class is
the pullback of that on \(Y\), and integration of a pulled-back
zero-cycle multiplies its degree by \(d\). Riemann--Roch therefore
gives \(\chi(\OO_{Y'})=d\chi(\OO_Y)\). Consequently
\[
 d\chi(\OO_Y)\le4,\qquad
 d\chi(\OO_Y)\le3\quad\text{if }\kappa(X,K_X)=-\infty .
\]
In the second inequality, a section of \(2dK_Y\) would push down to
a nonzero divisorial section on \(X\), a power of which is Cartier.

If \(\Alb(Y)=0\), the Picard scheme inequality
\cite[Thm.~4.2]{XZ} gives \(h^1(Y,\OO_Y)\le h^2(Y,\OO_Y)\).
Indeed, \(h^1-h^2\) is bounded above by the dimension of
\(\Pic^0(Y)\), whose reduction is dual to \(\Alb(Y)\). The
tangent space of the Picard scheme can be larger than its
dimension, which is why the term \(h^2\) is retained here.
Hence \(\chi(\OO_Y)\ge1-h^0(Y,K_Y)\). If all plurigenera vanish,
\(\chi(\OO_Y)\ge1\), so every finite Galois quotient of
\(\pi_1^{\et}(Y)\) has order at most three. The profinite group
itself then has order at most three. In detail, choose a finite
quotient of maximal order. The joint image with any other finite
quotient still maps onto the chosen one, so by maximality this
map is an isomorphism. Its kernel in the profinite group is
therefore contained in the kernel of every finite quotient.
Their intersection is trivial. If a cover has \(d\ge5\),
we instead obtain \(\chi(\OO_Y)\le0\), so \(H^0(Y,K_Y)\ne0\).
For \(d=4\), either \(H^0(Y,K_Y)\ne0\) already or
\(\chi(\OO_{Y'})\ge4\), in which case Lemma~\ref{lem:twoforms}
gives a section of \(8K_Y\). Pushing these sections down proves the
remaining assertions.
\end{proof}

For a terminal threefold of maximal nef dimension in characteristic
three, \eqref{eq:zero} and \eqref{eq:boundary} together explain
where the linear growth argument ends. When the resolution
has trivial Albanese and \'etale fundamental group of order at most
three, the inequalities above allow \(\chi(\OO_Y)=1\) and all
plurigenera to vanish. Even in the degree-four case the construction
produces one section of \(8K_X\). A second independent section of
a common multiple would give a pencil and invoke
Lemma~\ref{lem:pencil}. Establishing that additional step, or ruling
out the remaining fundamental groups in the nonvanishing argument,
requires further input.

\section*{Declaration on the use of generative AI}
ChatGPT-6.2 assisted in developing the arguments.

\end{document}